\documentclass[reqno]{amsart}
\usepackage{amsmath}
\usepackage{amssymb}
\usepackage{amsthm}
\usepackage{mathtools}
\usepackage{letterswitharrows}
\usepackage{tikz-cd}
\usepackage{enumitem}
\setenumerate{label={\normalfont (\roman*)}}

\usepackage[utf8]{inputenc}
\usepackage[T1]{fontenc}
\usepackage{lmodern}
\usepackage[babel]{microtype}
\usepackage[english]{babel}
\usepackage{relsize}

\usepackage{seqsplit}
\usepackage{xstring}

\usepackage{graphicx}
\usepackage{subcaption}

\usepackage{geometry}
\usepackage{xcolor}
\colorlet{darkishRed}{red!60!black}
\colorlet{darkishBlue}{blue!60!black}
\colorlet{darkishGreen}{green!60!black}
\colorlet{darkblue}{blue!70!black}
\colorlet{darkishViolet}{violet}
\usepackage[linktoc=all]{hyperref}
\hypersetup{
	colorlinks,
    linkcolor={darkishBlue},
	citecolor={darkishGreen},
	urlcolor={darkishBlue}
}
\usepackage[abbrev, msc-links]{amsrefs}
\usepackage{aliascnt}
\usepackage[nameinlink, capitalise, noabbrev]{cleveref}
\crefformat{enumi}{#2#1#3}
\crefformat{equation}{#2(#1)#3}
\crefname{mainresult}{Theorem}{Theorems}
\usepackage{doi}

\renewcommand{\PrintDOI}[1]{\doi{#1}}

\newtheorem{theorem}{Theorem}[section]

\newtheorem{proposition}[theorem]{Proposition}
\newtheorem{corollary}[theorem]{Corollary}

\newtheorem{lemma}[theorem]{Lemma}

\newtheorem{setting}[theorem]{Setting}
\newtheorem{observation}[theorem]{Observation}

\newaliascnt{problem}{theorem}
\newtheorem{problem}[problem]{Problem}
\aliascntresetthe{problem}
\crefname{problem}{Problem}{Problems}

\theoremstyle{definition}

\newtheorem{definition}[theorem]{Definition}
\newaliascnt{construction}{theorem}
\newtheorem{construction}[construction]{Construction}
\aliascntresetthe{construction}
\crefname{construction}{Construction}{Constructions}
\theoremstyle{remark}
\newtheorem{remark}[theorem]{Remark}

\newtheorem*{acknowledgment}{Acknowledgement}
\newtheorem*{aidisclosure}{AI disclosure}
\newtheorem*{claim*}{Claim}

\crefname{claim}{Claim}{Claims}
\AtEndEnvironment{proof}{\setcounter{claim}{0}}

\usepackage{etoolbox}

\crefname{setting}{Setting}{Settings}
\crefname{observation}{Observation}{Observations}

\newcommand{\COMMENT}[1]{{}}

\let\theta=\vartheta
\let\rho=\varrho
\let\phi=\varphi

\makeatletter

\def\calCommandfactory#1{%
  \expandafter\def\csname c#1\endcsname{\mathcal{#1}}}
\def\frakCommandfactory#1{%
  \expandafter\def\csname frak#1\endcsname{\mathfrak{#1}}}

\newcounter{ctr}
\loop
  \stepcounter{ctr}
  \edef\X{\@Alph\c@ctr}
  \expandafter\calCommandfactory\X
  \expandafter\frakCommandfactory\X
\ifnum\thectr<26
\repeat

\newcounter{mylabelcounter}

\makeatletter
\newcommand{\labelText}[2]{%
#1\refstepcounter{mylabelcounter}%
\immediate\write\@auxout{%
  \string\newlabel{#2}{{1}{\thepage}{{\unexpanded{#1}}}{mylabelcounter.\number\value{mylabelcounter}}{}}%
}%
}

\newcommand{\defn}[1]{{\color{darkishRed}{\emph{#1}}}}
\newcommand{\casen}[1]{{\color{darkishViolet}{\emph{#1}}}}
\usepackage{needspace}
\input{Figures.tex}
\title{Planar support recognition is $\mathrm{NP}$-complete for linear $3$-uniform hypergraphs}
\author{Joseph Devine}
\begin{document}
\begin{abstract}
    A \emph{support} of a hypergraph is a graph on the same vertex set in which every hyperedge induces a connected subgraph. We prove that deciding whether a hypergraph has a planar support is $\mathrm{NP}$-complete even when every hyperedge contains exactly three vertices, any two distinct hyperedges intersect in at most one vertex and every vertex belongs to at most four hyperedges. This answers a question of Johnson and Pollak from 1987 in the negative, unless $\mathrm{P}=\mathrm{NP}$.
\end{abstract}
\maketitle

\section{Introduction}

How can planarity be extended beyond graphs? This question has been studied through matroid duality~\cite{Tutte1965} and the embeddability of higher-dimensional simplicial complexes~\cite{Carmesin2026,deMesmay2020}. Hypergraphs provide another setting, in which an edge may contain more than two vertices.

Here we study planar supports of hypergraphs. A \defn{support} of a hypergraph is a graph on the same vertex set in which every hyperedge induces a connected subgraph.

There are several notions of hypergraph planarity. One requires the bipartite incidence graph to be planar~\cite[Section~1.3]{Zykov1974}. Johnson and Pollak introduced two further notions~\cite{JohnsonPollak1987}. A hypergraph is \defn{vertex-planar} if its vertices can be represented by distinct faces of a plane graph such that, for each hyperedge, the union of the faces representing its vertices has connected interior. It is \defn{hyperedge-planar} if its hyperedges can be represented by distinct faces of a plane graph such that, for every set $S$ of vertices contained in at least one hyperedge, the union of the faces representing hyperedges containing $S$ has connected interior. In both definitions, faces are taken together with their boundaries. The existence of a planar support is equivalent to vertex-planarity~\cite[Lemma~8]{JohnsonPollak1987}.

Johnson and Pollak proved that deciding whether a hypergraph has a planar support is $\mathrm{NP}$-complete~\cite{JohnsonPollak1987}. Buchin, van Kreveld, Meijer, Speckmann and Verbeek later gave a simpler proof and showed that deciding whether a $2$-outerplanar support exists is also $\mathrm{NP}$-complete~\cite{Buchin2011}. Both papers use hyperedges of unbounded size in their planar support hardness reductions.

For fixed $r$ and a fixed number of hyperedges, van Bevern, Kanj, Komusiewicz, Niedermeier and Sorge~\cite{vanBevern2024} gave a linear-time algorithm for finding an $r$-outerplanar support.

Johnson and Pollak asked whether vertex-planarity or hyperedge-planarity can be decided in polynomial time when the maximum hyperedge size is bounded by a fixed constant~\cite[p.~324]{JohnsonPollak1987}. When every hyperedge contains at most two vertices, planar support recognition reduces to ordinary graph planarity. The next case is when every hyperedge contains exactly three vertices. A hypergraph is \defn{$3$-uniform} if every hyperedge contains exactly three vertices. It is \defn{linear} if any two distinct hyperedges intersect in at most one vertex. We prove that planar support recognition is $\mathrm{NP}$-complete even for linear $3$-uniform hypergraphs of maximum degree at most four. This answers Johnson and Pollak's question for vertex-planarity in the negative unless $\mathrm{P}=\mathrm{NP}$.

\section{Terminology}\label{sec:terminology}

For standard graph-theoretic terminology, we refer to Diestel~\cite{Diestel2025}. For standard complexity-theoretic terminology, we refer to Garey and Johnson~\cite{GareyJohnson1979}.

A \defn{hypergraph} is a pair $H=(V,\mathcal E)$, where $V$ is a finite vertex set and $\mathcal E$ is a set of non-empty subsets of $V$, called \defn{hyperedges}. The \defn{degree} of a vertex is the number of hyperedges containing it. A hypergraph is \defn{$3$-uniform} if every hyperedge contains exactly three vertices. It is \defn{linear} if any two distinct hyperedges intersect in at most one vertex. We write $uvw$ for the hyperedge $\{u,v,w\}$.

The \defn{incidence graph} of $H$ is the bipartite graph with one vertex for each vertex of $H$ and one vertex for each hyperedge of $H$. The vertices representing $x\in V$ and $E\in\mathcal E$ are adjacent precisely when $x\in E$.

A \defn{support} of a hypergraph $H=(V,\mathcal E)$ is a simple graph $G$ with vertex set $V$ such that $G[E]$ is connected for every hyperedge $E\in\mathcal E$. A \defn{plane support} is a planar support with a fixed plane embedding.

\section{Source problem}\label{sec:source-problem}

\begin{problem}\label{prob:source}
    Decide whether a given $3$-CNF formula is satisfiable, where each clause contains exactly three literals on distinct variables and the variable-clause incidence graph is planar and $3$-connected.
\end{problem}

\begin{theorem}[{\cite{Kratochvil1994}}]\label{thm:source}
    \cref{prob:source} is $\mathrm{NP}$-complete.
\end{theorem}

\begin{problem}\label{prob:cubic-source}
    Consider a $3$-CNF formula whose clauses each contain exactly three literals on distinct variables, together with equality constraints $x=y$ between distinct variables. Obtain a graph $Q$ by starting with the variable-clause incidence graph and then adding an edge $xy$ for each equality constraint $x=y$. Edges joining variables to clauses are labelled by the signs of the corresponding literals. Assume that $Q$ is simple, cubic and $3$-connected and is supplied with a plane embedding.

    Decide whether all clauses and equality constraints can be satisfied.
\end{problem}

\begin{figure}[htbp]
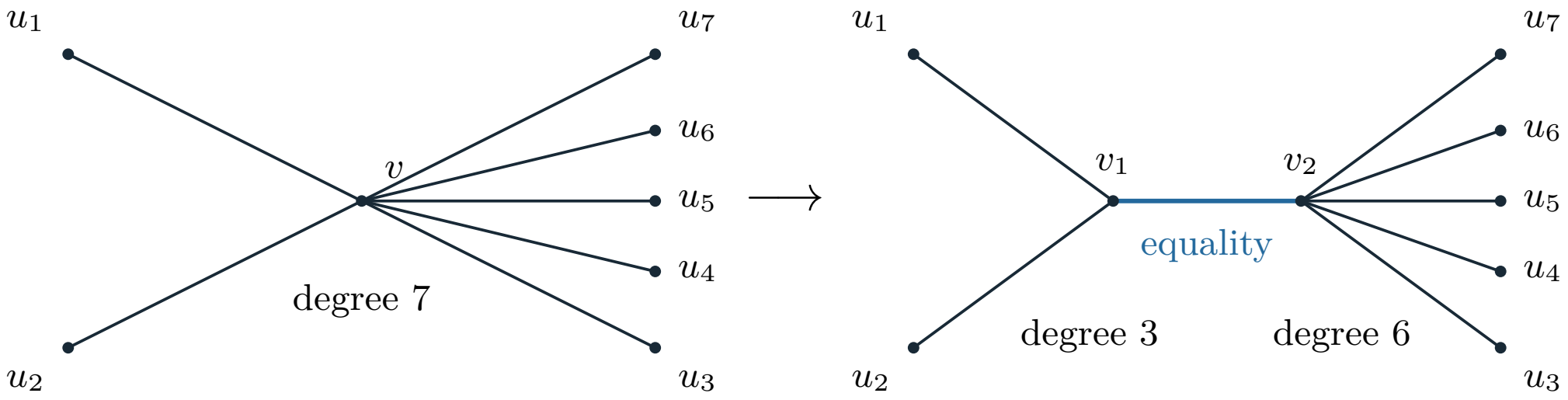

    \centering
    \FrameSplitDiagram
    \caption{Splitting a variable vertex of degree $7$ using consecutive groups of sizes $2$ and $5$. The new edge, in blue, requires the two new variables to have equal values.}
    \label{fig:split}
\end{figure}

\begin{lemma}\label{lem:cubic-source}
    \cref{prob:cubic-source} is $\mathrm{NP}$-complete.
\end{lemma}
\begin{proof}
    Membership in $\mathrm{NP}$ is immediate. For hardness, compute a plane embedding of the incidence graph of an instance $\Phi$ of \cref{prob:source}. Clause vertices have degree three and variable vertices have degree at least three.

    Whenever a variable vertex $v$ has degree $d>3$, partition its incident edges into disjoint sets $E_1$ and $E_2$ of sizes $2$ and $d-2$, respectively, so that the two edges in $E_1$ are consecutive in the cyclic order around $v$. In the graph, delete $v$, introduce two new vertices $v_1,v_2$, add the edge $v_1v_2$ and replace each former edge $vu\in E_i$ by $v_i u$ for $i\in\{1,2\}$, preserving any edge label. Perform this replacement locally around $v$, leaving the rest of the plane embedding unchanged; see \cref{fig:split}. In the corresponding satisfiability instance, $v_1$ and $v_2$ represent new variables and the edge $v_1v_2$ represents the equality constraint $v_1=v_2$.

    This operation on the graph preserves simplicity and $3$-connectedness~\cite[Proposition~(5.2)]{Tutte1961}. Each replacement changes degree $d$ to degrees $3$ and $d-1$, so we obtain a cubic plane graph $Q$ after applying this operation linearly many times. The copies of each original variable are connected by edges representing equality constraints, so the resulting instance is satisfiable if and only if $\Phi$ is. We therefore have a polynomial-time reduction from \cref{prob:source} to \cref{prob:cubic-source}.
\end{proof}

\begin{remark}
    Cai, Lu and Xia~\cite[Section~6]{CaiLuXia2014} use a similar construction: they replace variables by several copies and add equality constraints forcing the copies to take the same value, so that each variable occurs in at most three constraints.
\end{remark}

\section{Construction}\label{sec:reduction}

\begin{figure}[htbp]
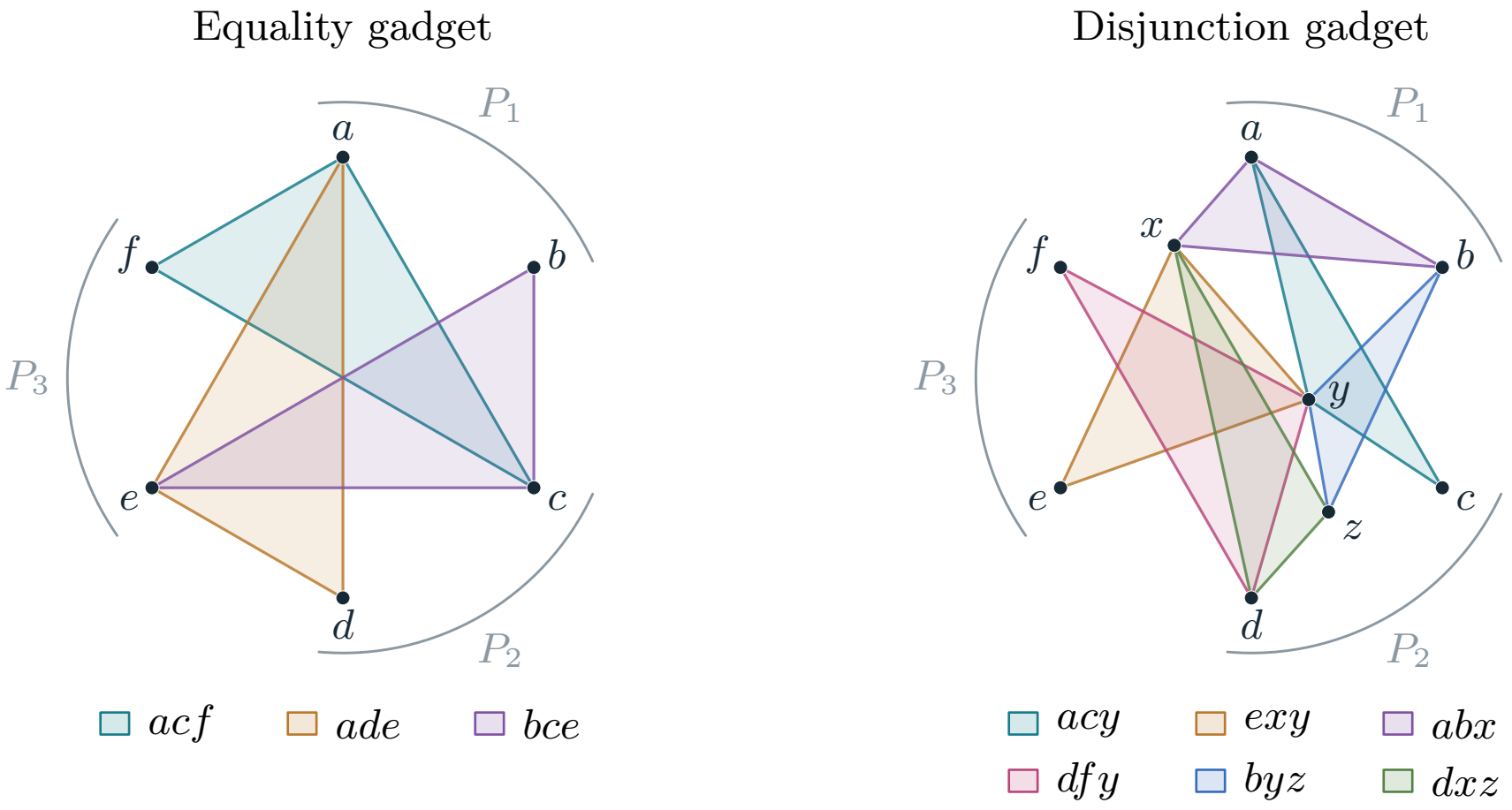

    \centering
    \GadgetsDiagram
    \caption{The equality gadget and the disjunction gadget. Each coloured triangle represents one hyperedge, consisting of its three corner vertices. Grey arcs mark the ports.}
    \label{fig:gadgets}
\end{figure}

\begin{definition}\label{def:gadgets}
    The \defn{equality gadget} is the hypergraph with vertices $a$, $b$, $c$, $d$, $e$ and $f$ and hyperedges $acf$, $ade$ and $bce$.

    The \defn{disjunction gadget} is the hypergraph with vertices $a$, $b$, $c$, $d$, $e$, $f$, $x$, $y$ and $z$ and hyperedges $acy$, $exy$, $abx$, $dfy$, $byz$ and $dxz$.

    In both gadgets, the vertices $a$, $b$, $c$, $d$, $e$ and $f$ are the \defn{terminals}, grouped into the ordered pairs $P_1=(a,b)$, $P_2=(c,d)$ and $P_3=(e,f)$, called \defn{ports}. See \cref{fig:gadgets}.
\end{definition}

\begin{figure}[htbp]
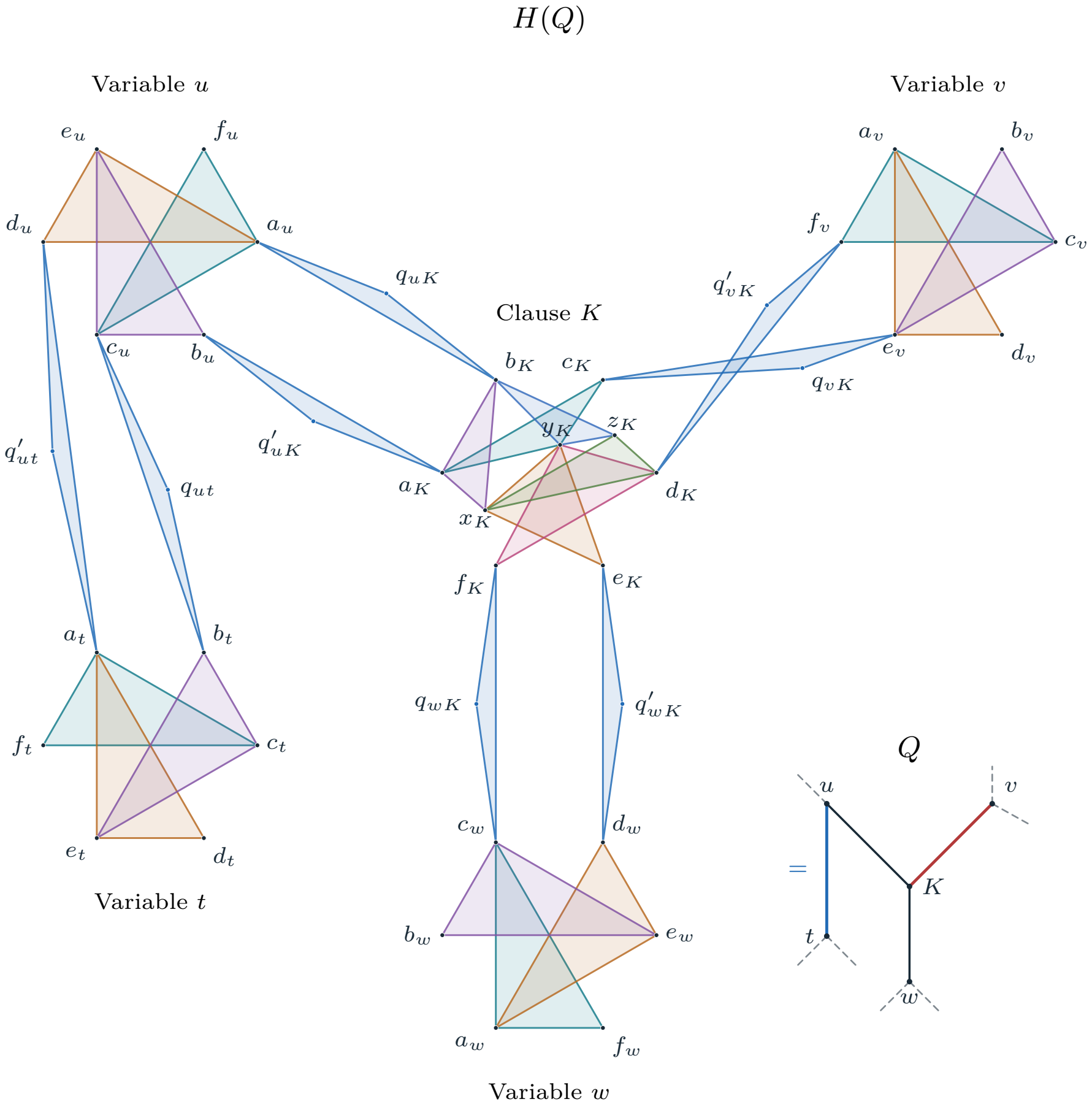

    \centering
    \AssemblyDiagram
    \caption{Corresponding parts of $H(Q)$ and $Q$ for the clause $K=(u\vee\neg v\vee w)$ together with the equality constraint $u=t$. Coloured triangles represent hyperedges. The red and blue edges in $Q$ indicate the negated occurrence of $v$ and the equality edge $tu$, respectively. Dashed segments in $Q$ indicate omitted edges whose connection triples are not shown in $H(Q)$.}
    \label{fig:assembly}
\end{figure}

\begin{construction}\label{con:hypergraph}
    Let $Q$ be the plane graph representing an instance of \cref{prob:cubic-source}. The hypergraph $H(Q)$ is obtained from the disjoint union of a copy of the equality gadget for each variable vertex of $Q$ and a copy of the disjunction gadget for each clause vertex by adding the vertices and hyperedges described below. For each $v\in V(Q)$, denote the corresponding gadget copy by $H_v$ and subscript its vertex labels by $v$.
    
    At each vertex $v\in V(Q)$, list its incident edges as $e_1$, $e_2$ and $e_3$ in clockwise order in the embedding of $Q$, starting with an arbitrarily chosen edge, and assign $e_i$ to port $P_i$ of the corresponding gadget for $i\in\{1,2,3\}$.

    For each edge $e$ of $Q$, let $(p_0,p_1)$ and $(r_0,r_1)$ be its assigned ports at its ends. Add two new vertices $q_e$ and $q'_e$ to the vertex set of $H(Q)$. If $e$ joins two variable vertices, or joins the vertex for a variable $x$ to the vertex for a clause in which $x$ occurs without negation, add the hyperedges $\{p_0,r_1,q_e\}$ and $\{p_1,r_0,q'_e\}$. If $e$ joins the vertex for a variable $x$ to the vertex for a clause in which $\neg x$ occurs, add the hyperedges $\{p_0,r_0,q_e\}$ and $\{p_1,r_1,q'_e\}$. In either case, call these two hyperedges the \defn{connection triples} for $e$. See \cref{fig:assembly}.
\end{construction}

\begin{observation}\label{obs:polynomial-construction}
    The hypergraph $H(Q)$ in \cref{con:hypergraph} can be constructed in time polynomial in the size of $Q$.
\end{observation}
\begin{proof}
    For each vertex of $Q$, copying its gadget and assigning its three ports using the given cyclic order takes constant time. For each edge, selecting the prescribed pairing and adding two vertices and two hyperedges also takes constant time. Thus the construction takes $O(|V(Q)|+|E(Q)|)$ time.
\end{proof}

\section{Correctness of the reduction}\label{sec:correctness}

\subsection{From a satisfying assignment to a plane support}\label{sec:forward}

\begin{definition}\label{def:states}
    Consider a plane support of the equality gadget or the disjunction gadget, such that its six terminals lie on a circle, the two terminals of each port are consecutive in the cyclic order around the circle and the ports occur clockwise in the order $P_1,P_2,P_3$. For a port $P_i=(p_0,p_1)$, its \defn{bit} is $0$ if $p_1$ is the next terminal encountered when traversing the circle clockwise from $p_0$; otherwise, it is $1$. The \defn{state} of the plane support is $s_1s_2s_3$, where $s_i$ is the bit at $P_i$.
\end{definition}

\begin{figure}[htbp]
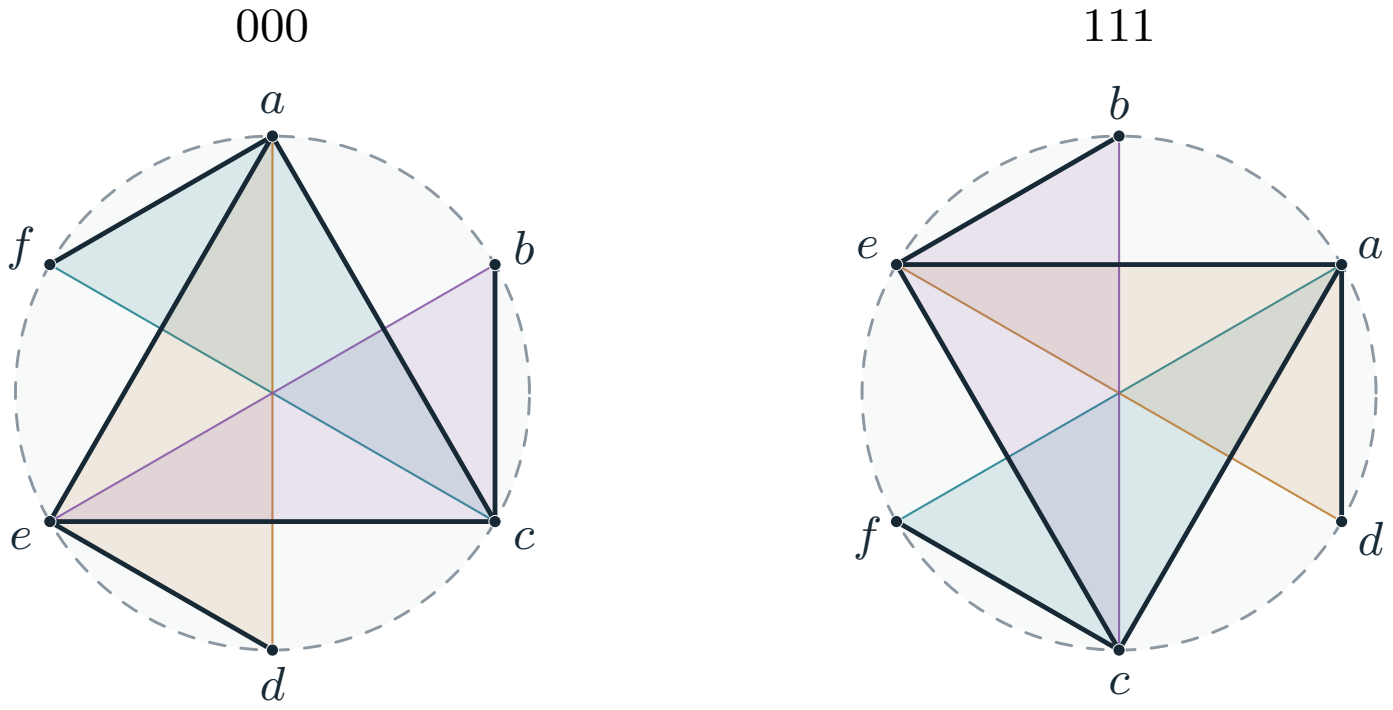

    \centering
    \VariableSupportsDiagram
    \caption{Plane supports of the equality gadget in states $000$ and $111$ inside discs. The support edges are in black.}
    \label{fig:equality}
\end{figure}

\begin{lemma}\label[lemma]{lem:variable-drawings}
    The equality gadget admits plane supports in states $000$ and $111$, with its terminals on the boundary of a closed disc $D$ in clockwise orders $abcdef$ and $badcfe$, respectively, and all edge interiors in $\operatorname{int}(D)$.
\end{lemma}
\begin{proof}
    In each drawing in \cref{fig:equality}, every hyperedge induces a connected subgraph and the support edges do not cross. The terminal orders and containment conditions are as required.
\end{proof}

\begin{figure}[htbp]
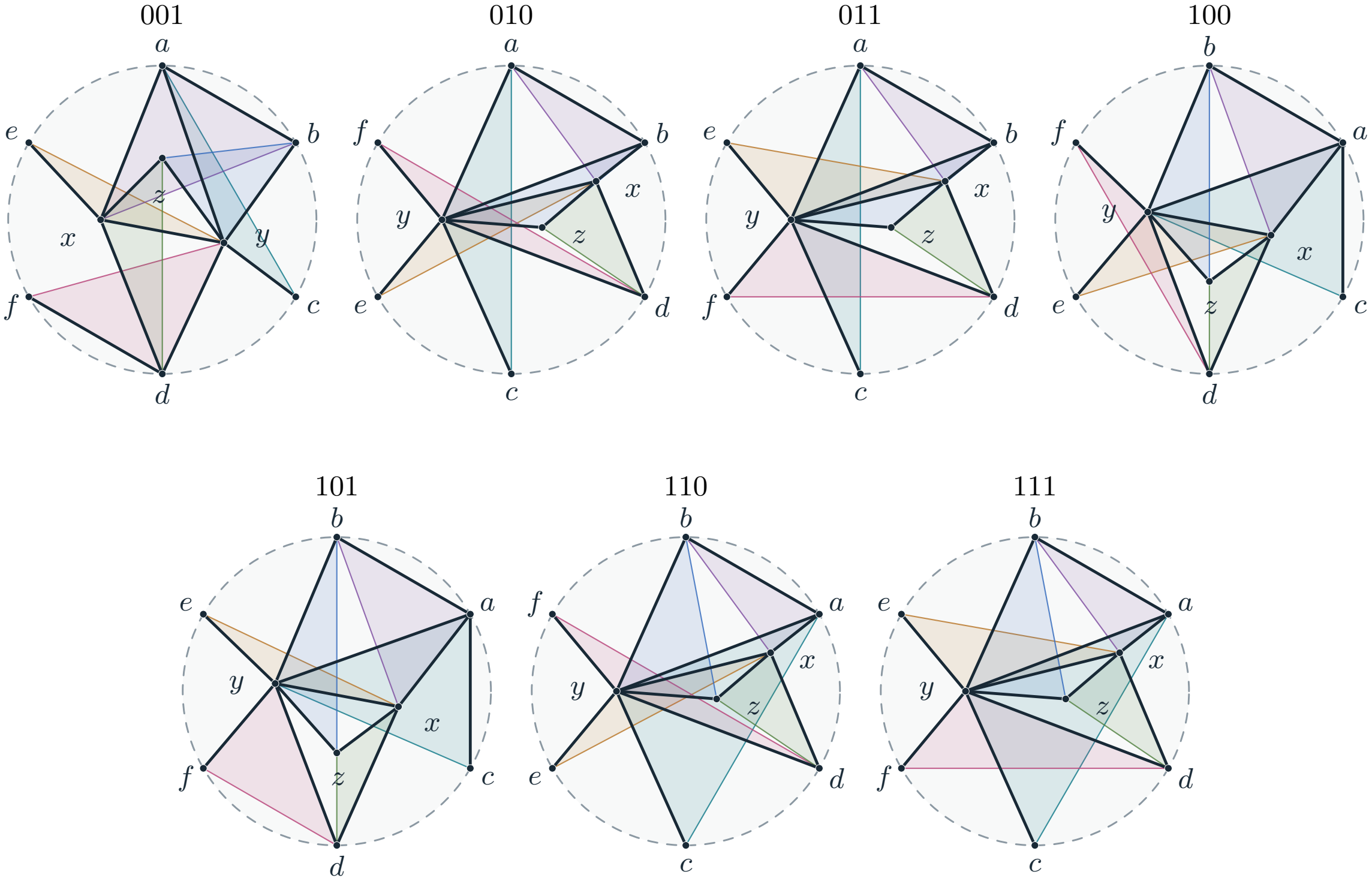

    \centering
    \ClauseSupportsDiagram
    \caption{Plane supports of the disjunction gadget in all seven non-zero states inside discs. The support edges are in black.}
    \label{fig:witnesses}
\end{figure}

\begin{lemma}\label[lemma]{lem:clause-drawings}
    The disjunction gadget has a plane support in each state other than $000$, such that its terminals are on the boundary of a closed disc $D$, the terminals of each port are consecutive and the ports are in clockwise order $P_1$, $P_2$ and $P_3$. The vertices $x$, $y$ and $z$ and all edge interiors lie in $\operatorname{int}(D)$.
\end{lemma}
\begin{proof}
    In each graph shown in \cref{fig:witnesses}, every hyperedge induces a connected subgraph, so it is a support of the disjunction gadget. The edges do not cross. The terminals lie on the boundary of $D$, with the two terminals of each port consecutive and the ports in clockwise order $P_1,P_2,P_3$. The vertices $x$, $y$ and $z$ and all edge interiors lie in $\operatorname{int}(D)$.
\end{proof}

\begin{figure}[htbp]
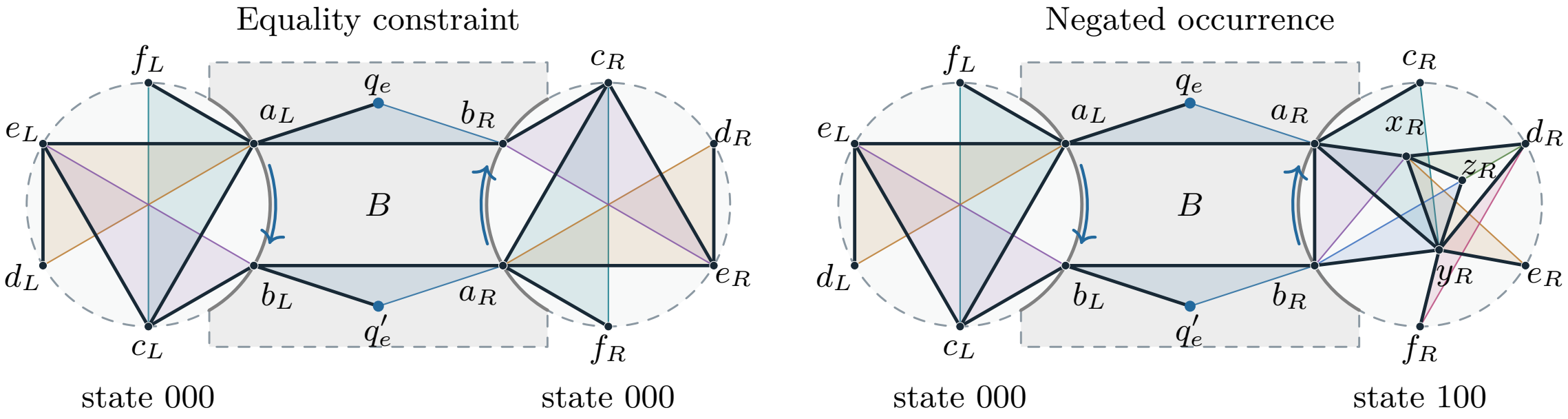

    \centering
    \MatchingsDiagram
    \caption{The shaded region $B$ is the image of the unit square, whose vertical sides map to the solid curved sides. Arrows indicate clockwise order.}
    \label{fig:matchings}
\end{figure}

\begin{observation}\label{obs:matching}
    Let $H_p$ and $H_r$ be vertex-disjoint hypergraphs, each of which is a copy of the equality gadget or the disjunction gadget. Let $(p_0,p_1)$ and $(r_0,r_1)$ be ports of $H_p$ and $H_r$, respectively. Let $D_p$ and $D_r$ be disjoint closed discs. Fix plane supports of $H_p$ and $H_r$ contained inside $D_p$ and $D_r$, respectively, such that the terminals of $H_p$ lie on the boundary of $D_p$ and the terminals of $H_r$ lie on the boundary of $D_r$. On each disc boundary, the terminals of each port are consecutive and the ports occur clockwise in the order $P_1,P_2,P_3$.

    Let $B$ be a region in the plane and let $\varphi:[0,1]^2\to B$ be a homeomorphism. Suppose that the images of the square's left and right sides are exactly $B\cap D_p$ and $B\cap D_r$, respectively. The terminals in these intersections are exactly $p_0$ and $p_1$, and $r_0$ and $r_1$, respectively.

    Then the edges $p_0r_1$ and $p_1r_0$ can be embedded without crossings in $B$ when the port bits agree and the edges $p_0r_0$ and $p_1r_1$ can be embedded without crossings in $B$ when they differ.
\end{observation}
\begin{proof}
    The homeomorphism $\varphi$ either preserves or reverses cyclic boundary order. Without loss of generality, we may assume that it preserves clockwise order.

    Along the portions of the disc boundaries meeting $B$, clockwise order corresponds in square coordinates to decreasing height on the left side and increasing height on the right side. Thus $(p_0,p_1)$ has bit $0$ exactly when $\varphi^{-1}(p_0)$ is higher than $\varphi^{-1}(p_1)$ and $(r_0,r_1)$ has bit $0$ exactly when $\varphi^{-1}(r_1)$ is higher than $\varphi^{-1}(r_0)$.

    With straight line segments, join the higher points and join the lower points on the left and right of the unit square together. These segments do not cross and their images under $\varphi$ join $p_0$ to $r_1$ and $p_1$ to $r_0$ when the port bits agree and $p_0$ to $r_0$ and $p_1$ to $r_1$ when they differ; see \cref{fig:matchings}. Since $\varphi$ is a homeomorphism, these images are disjoint.
\end{proof}

\begin{proposition}\label[proposition]{prop:complete}
    If an instance of \cref{prob:cubic-source} with graph $Q$ is satisfiable, then $H(Q)$ has a plane support.
\end{proposition}
\begin{proof}
    Fix a satisfying assignment of the instance. For each $v\in V(Q)$, let $D_v$ be a closed disc with $v\in\operatorname{int}(D_v)$ such that, for every distinct $u,v\in V(Q)$, the discs $D_u$ and $D_v$ are disjoint and, moreover, each edge incident with $v$ meets $\partial D_v$ exactly once and no other edge meets $D_v$. For each edge $e=uv\in E(Q)$, let $B_e$ be a region that contains the part of $e$ outside any of the discs, together with a homeomorphism $\varphi_e:[0,1]^2\to B_e$ such that $\varphi_e(\{0\}\times[0,1])=B_e\cap D_u$ and $\varphi_e(\{1\}\times[0,1])=B_e\cap D_v$. Choose these regions also to be pairwise disjoint, such that $B_e$ does not meet any discs other than those corresponding to the endvertices of $e$.

    Using \cref{lem:variable-drawings}, choose equality-gadget plane supports contained in discs, which are in states $000$ and $111$ for false and true variables, respectively. Using \cref{lem:clause-drawings}, choose a disjunction-gadget plane support contained in a disc for each clause whose port bits are the truth values of its literals. By \cref{con:hypergraph}, the clockwise port order agrees with the incident-edge order in $Q$. For each $v\in V(Q)$, we can therefore map the disc containing its chosen support onto $D_v$ by an orientation-preserving homeomorphism, placing the terminals of each port on $D_v\cap B_e$ for its assigned edge $e$.

    For each $e\in E(Q)$, add an edge between the two gadget vertices of each connection triple for $e$. Using \cref{obs:matching}, embed these two edges without crossings in $B_e$ as the images under $\varphi_e$ of disjoint straight line segments in the unit square. For each connection triple $prq$ for $e$, where $p$ and $r$ are gadget vertices, attach $q$ as a leaf at $p$ inside $B_e$. Every hyperedge of $H(Q)$ induces a connected subgraph of the resulting plane graph, so this graph is a plane support of $H(Q)$.
\end{proof}

\subsection{From a planar support to a satisfying assignment}\label{sec:reverse}

\begin{setting}\label{setting:reverse}
    Let $Q$ be the plane graph representing an instance of \cref{prob:cubic-source}. Let $G$ be a plane support of $H(Q)$.

    For each $e\in E(Q)$, write its connection triples as $\{p_e,r_e,q_e\}$ and $\{p'_e,r'_e,q'_e\}$, where $p_e$, $r_e$, $p'_e$ and $r'_e$ are gadget vertices. Obtain $G_0$ from $G$ by firstly deleting every edge whose endvertices lie neither in the vertex set of a single gadget copy in $H(Q)$ nor in a single connection triple. Then, for each $e\in E(Q)$, delete $q_e$ if $p_er_e$ is present; otherwise, suppress $q_e$. Apply the same rule to $p'_e$, $r'_e$ and $q'_e$. Let $G_0$ have the embedding inherited from $G$ and let $M_e:=\{p_er_e,p'_er'_e\}$.

    For each $v\in V(Q)$, let $G_v:=G_0[V(H_v)]$. Let $\widehat Q$ be the plane multigraph obtained by contracting each subgraph $G_v$ to a vertex $v$ in $G_0$ and deleting the resulting loops. For each edge $xy\in M_e$ with $x\in V(G_v)$ and $y\in V(G_w)$, label the edge in $\widehat Q$ obtained after contraction by $x$ at its endvertex $v$ and by $y$ at its endvertex $w$.
\end{setting}

\begin{remark}
    Suppose that $p_er_e\notin E(G)$. Since $G[\{p_e,r_e,q_e\}]$ is connected, $p_eq_e,q_er_e\in E(G)$. After the edge deletions in \cref{setting:reverse}, the only edges incident with $q_e$ are $p_eq_e$ and $q_er_e$. Thus $q_e$ has degree two and can indeed be suppressed. Similarly, $q'_e$ can be suppressed when $p'_er'_e\notin E(G)$.

    Each $G_v$ is a support of $H_v$. Every hyperedge of the equality gadget intersects $acf$ and every hyperedge of the disjunction gadget intersects $exy$. Since the hyperedges cover all gadget vertices and they each induce a connected subgraph, it follows that $G_v$ is connected. Thus the contractions in \cref{setting:reverse} are also valid.
\end{remark}

\begin{observation}\label{obs:gadget-contraction}
    Assume \cref{setting:reverse}. The underlying multigraph of $\widehat Q$ is obtained from $Q$ by doubling every edge.
\end{observation}
\begin{proof}
    For each $e=uv\in E(Q)$, the two edges of $M_e$ become parallel edges joining $u$ and $v$ after contraction. Every other edge of $G_0$ has both endvertices in a single $G_v$ and is deleted as a loop.
\end{proof}

\begin{lemma}\label{lem:consecutive-ports}
    Assume \cref{setting:reverse}. Let $e=uv\in E(Q)$. Let $f$ and $g$ be the two edges obtained from $M_e$ when $G_u$ and $G_v$ are contracted to $u$ and $v$. These are the two parallel edges joining $u$ and $v$ in $\widehat Q$. Then $f$ and $g$ are consecutive in the cyclic order of incident edges at both $u$ and $v$. Moreover, if $g$ immediately follows $f$ clockwise at $u$, then $f$ immediately follows $g$ clockwise at $v$.
\end{lemma}
\begin{proof}
    In the embedding of $\widehat Q$, the edges $f$ and $g$ together form a simple closed curve $C$. Since $Q$ is $3$-connected, $Q-\{u,v\}$ is connected. By \cref{obs:gadget-contraction}, $\widehat Q-\{u,v\}$ is obtained from this graph by doubling every edge, so it is also connected. Since $\widehat Q-\{u,v\}$ is connected and disjoint from $C$, it lies entirely on one side of $C$. Since $Q$ is simple, $f$ and $g$ are the only edges between $u$ and $v$. Every other edge therefore has at least one endvertex in $\widehat Q-\{u,v\}$, so its interior lies on that same side. The other side of $C$ is therefore a face bounded by $f$ and $g$, so these edges are consecutive at both $u$ and $v$. Because $f$ and $g$ bound a face, $g$ immediately follows $f$ clockwise at $u$ if and only if $f$ immediately follows $g$ clockwise at $v$.
\end{proof}

\begin{observation}\label{obs:global-orientation}
    Assume \cref{setting:reverse}. The pairs of incident edges corresponding to the ports occur either in clockwise order $P_1,P_2,P_3$ at every vertex of $\widehat Q$ or in clockwise order $P_1,P_3,P_2$ at every vertex of $\widehat Q$.
\end{observation}
\begin{proof}
    For each $e=uv\in E(Q)$, delete one of the two parallel edges of $\widehat Q$ obtained from $M_e$ when $G_u$ and $G_v$ are contracted to $u$ and $v$. By \cref{obs:gadget-contraction}, the resulting plane graph has underlying graph $Q$. By \cref{lem:consecutive-ports}, its clockwise edge orders are the cyclic orders of the three pairs at each vertex of $\widehat Q$. The graph $Q$ is simple and $3$-connected so, by Whitney's theorem~\cite{Brinkmann2021}, these orders either agree at every vertex with those in the embedding of $Q$ used to assign the ports in \cref{con:hypergraph}, or are reversed at every vertex. In \cref{con:hypergraph}, the ports were assigned to the incident edges in clockwise order $P_1,P_2,P_3$.
\end{proof}

\begin{figure}[htbp]
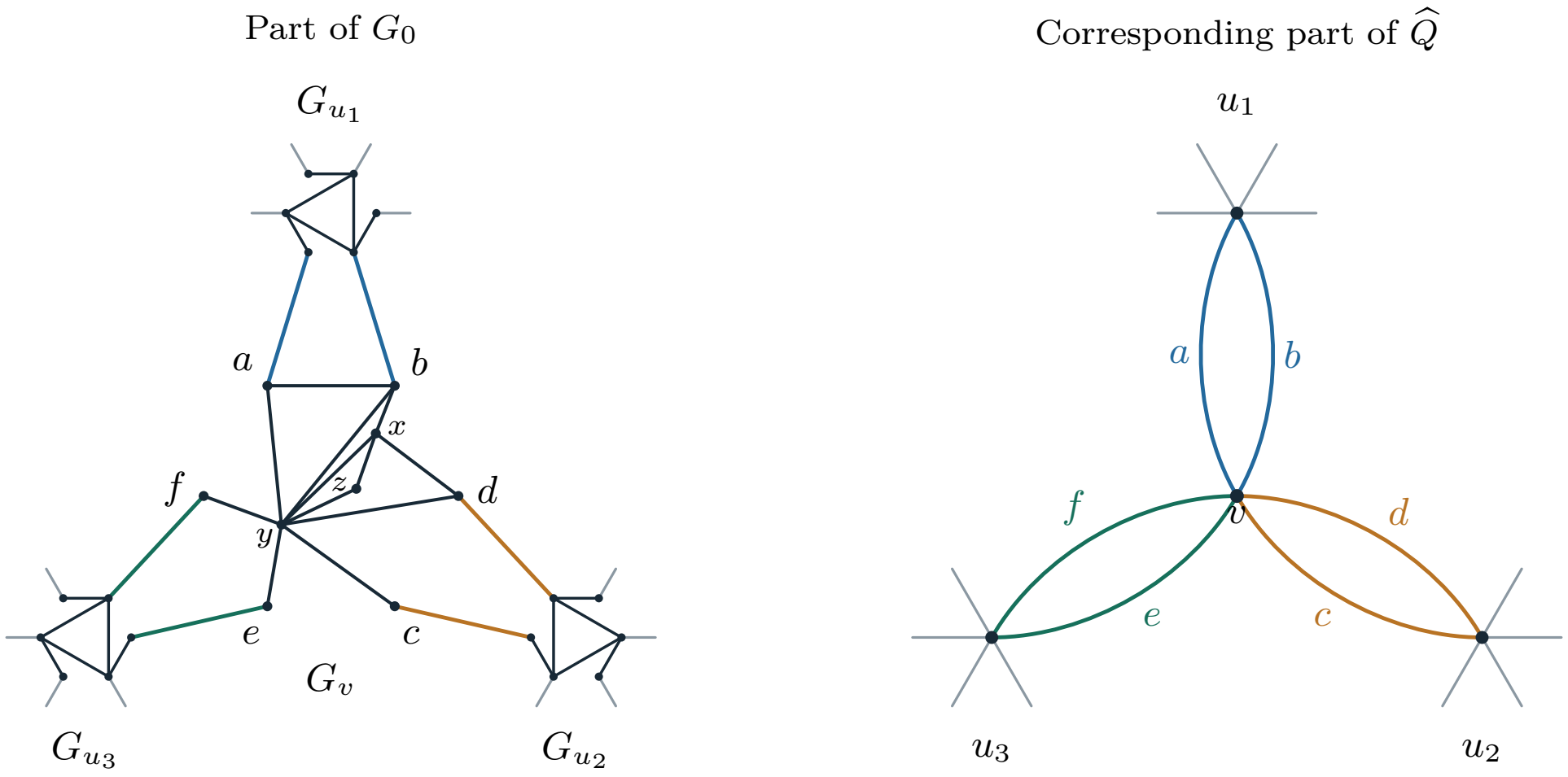

    \centering
    \ContractionDiagram
    \caption{Here $G_v$ is a support of a disjunction gadget and has state $010$. Each of $G_{u_1}$, $G_{u_2}$ and $G_{u_3}$ is a support of an equality gadget. Each coloured pair becomes two parallel edges after contraction. The labels on the right record the original endvertices in $G_v$.}
    \label{fig:contraction}
\end{figure}

\begin{definition}\label{def:port-bits}
    Assume \cref{setting:reverse}. At each vertex $v$ of $\widehat Q$, read the cyclic order of incident edges in the direction in which the pairs corresponding to $P_1$, $P_2$ and $P_3$ occur in this order.

    A port $P=(p_0,p_1)$ of the gadget copy in $H(Q)$ corresponding to $v$ has \defn{bit} $0$ if the edge labelled $p_1$ immediately follows the edge labelled $p_0$ in this direction; otherwise, it has bit $1$. The \defn{state} of $G_v$ is $s_1s_2s_3$, where $s_i$ is the bit of $P_i$. See \cref{fig:contraction}.
\end{definition}

\begin{observation}\label{obs:connection-bits}
    Assume \cref{setting:reverse}. For each edge $e=uv$ of $Q$, the ports to which $e$ is assigned in $H_u$ and $H_v$ have different bits if and only if $e$ represents a negated occurrence.
\end{observation}

\begin{proof}
    By \cref{obs:global-orientation}, the pairs of incident edges corresponding to $P_1$, $P_2$ and $P_3$ occur in, say, clockwise order at every vertex of $\widehat Q$. By \cref{lem:consecutive-ports}, if one of the two parallel edges between $u$ and $v$ in $\widehat Q$ immediately follows the other clockwise at $u$, then the same edge immediately precedes the other clockwise at $v$. Write the ports to which $e$ is assigned in $H_u$ and $H_v$ as $(p_0,p_1)$ and $(r_0,r_1)$, respectively. For an equality constraint or a non-negated occurrence, \cref{con:hypergraph} pairs $p_0$ with $r_1$ and $p_1$ with $r_0$. Thus the first port has bit $0$ if and only if the second port has bit $0$, so their bits are equal. For a negated occurrence, the construction pairs $p_0$ with $r_0$ and $p_1$ with $r_1$. Thus the first port has bit $0$ if and only if the second port has bit $1$, so their bits are not equal.
\end{proof}

\begin{lemma}\label{lem:alternation}
    Assume \cref{setting:reverse}. Let $v\in V(Q)$ and let $p$, $q$, $r$ and $s$ be four distinct vertices of $G_v$. Suppose that the edges labelled $p$, $q$, $r$ and $s$ incident with $v$ in $\widehat Q$ occur in this cyclic order. Then $G_v$ contains no vertex-disjoint paths joining $p$ to $r$ and $q$ to $s$.
\end{lemma}
\begin{proof}
    Since $Q-v$ and each remaining $G_u$ are connected, $G_0-V(G_v)$ is connected. Let $F$ be the plane graph obtained by contracting this subgraph to a vertex $h$ and deleting loops. In the plane multigraph obtained by contracting $G_v$ in $F$ and deleting loops, the clockwise cyclic order of the $hv$-edges at $h$ is the reverse of their clockwise cyclic order at $v$. The clockwise cyclic order at $v$ in this multigraph is the same as the clockwise cyclic order of the labelled edges at $v$ in $\widehat Q$. Thus, in the embedding of $F$, these four edges occur around $h$ in the cyclic order $hp,hs,hr,hq$, up to reversal.

    Suppose that $P$ and $R$ are vertex-disjoint paths in $G_v$ which join $p$ to $r$ and $q$ to $s$, respectively. In the embedding of $F$, the path $P$ together with $hp$ and $hr$ forms a simple closed curve $C$. The cyclic order at $h$ places $q$ and $s$ on opposite sides of $C$, so $R$ and $P$ must share at least one vertex, which contradicts that they are vertex-disjoint.
\end{proof}

\begin{figure}[htbp]
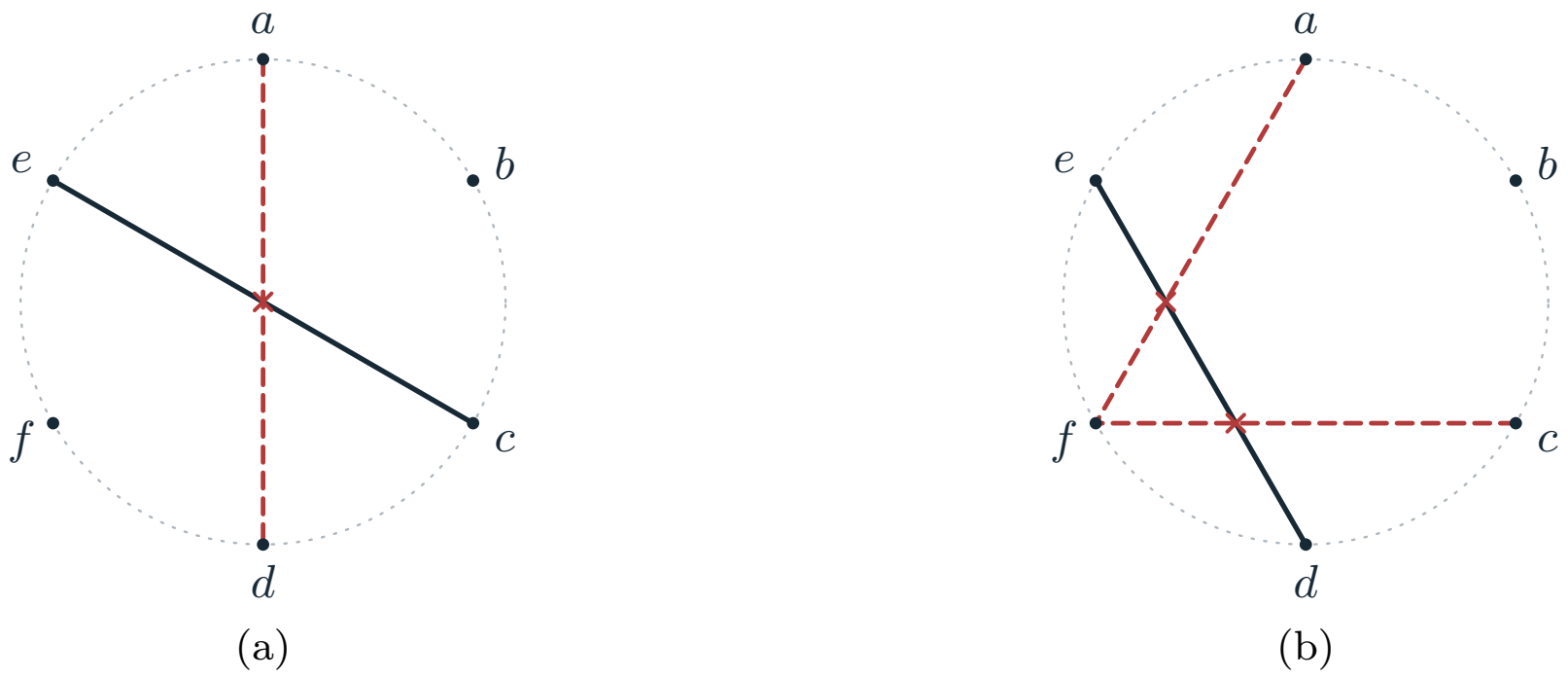

    \centering
    \EqualityObstructionDiagram
    \caption{Excluding unequal port bits for the equality gadget. The argument also applies to $bacdfe$.}
    \label{fig:equality-obstruction}
\end{figure}

\begin{lemma}\label{lem:equality}
    Assume \cref{setting:reverse}. If $v$ is a variable vertex of $Q$, then $G_v$ has state $000$ or $111$.
\end{lemma}
\begin{proof}
    Omit the subscript $v$ from the vertex names. Without loss of generality, suppose that the port pairs at $v$ occur clockwise in the order $P_1,P_2,P_3$. Let $s_1s_2s_3$ be the state of $G_v$ and suppose that $s_1$, $s_2$ and $s_3$ are not all equal. Since the equality gadget is invariant under the relabelling $(a,b,c,d,e,f)\mapsto(c,d,e,f,a,b)$, we may assume that $s_2=0$ and $s_3=1$. The labelled edges at $v$ then occur in the clockwise cyclic order $a,b,c,d,f,e$ or $b,a,c,d,f,e$.

    Since $G_v[\{b,c,e\}]$ is connected, it contains a $c$--$e$ path disjoint from $a$ and $d$. The labels $a,c,d,e$ occur in this cyclic order so, by \cref{lem:alternation}, we have $ad\notin E(G_v)$; see \cref{fig:equality-obstruction}(a). Since $G_v[\{a,d,e\}]$ is connected, $de\in E(G_v)$.

    The endvertices of $de$ alternate with those of $af$ in the cyclic order $adfe$ and with those of $cf$ in the cyclic order $cdfe$. Thus, by \cref{lem:alternation}, $f$ is not adjacent to $a$ or $c$; see \cref{fig:equality-obstruction}(b). This contradicts that $G_v[\{a,c,f\}]$ is connected.
\end{proof}

\begin{figure}[htbp]
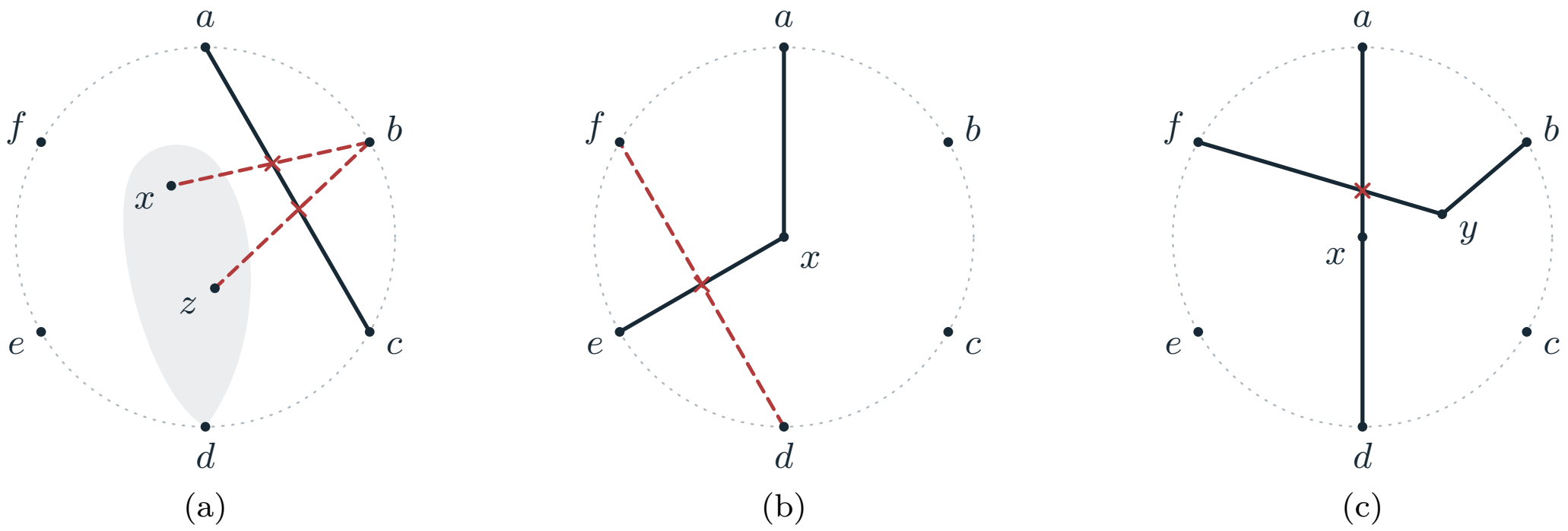

    \centering
    \ClauseObstructionDiagram
    \caption{Excluding state $000$ for the disjunction gadget. The shaded region represents the connected subgraph $G_v[\{d,x,z\}]$.}
    \label{fig:obstruction}
\end{figure}

\begin{lemma}\label{lem:clause}
    Assume \cref{setting:reverse}. If $v$ is a clause vertex of $Q$, then $G_v$ does not have state $000$.
\end{lemma}
\begin{proof}
    Suppose that $G_v$ has state $000$ and omit the subscript $v$ from the vertex names. Without loss of generality, suppose that the port pairs at $v$ occur clockwise in the order $P_1,P_2,P_3$. The labelled edges at $v$ in $\widehat Q$ therefore occur in the clockwise cyclic order $a,b,c,d,e,f$.

    Since $acy$ and $dxz$ are disjoint hyperedges of $H_v$, there is an $a$--$c$ path in $G_v[\{a,c,y\}]$ which is vertex-disjoint from both a $d$--$x$ path and a $d$--$z$ path in $G_v[\{d,x,z\}]$. If $bx\in E(G_v)$ or $bz\in E(G_v)$, then there is a $b$--$d$ path in $G_v$ which is vertex-disjoint from the $a$--$c$ path; see \cref{fig:obstruction}(a). Their endvertices alternate in the order $a,b,c,d$, which contradicts \cref{lem:alternation}. Therefore $bx,bz\notin E(G_v)$. Since $abx,byz\in\mathcal E(H_v)$, we have $ax,by\in E(G_v)$.

    Since $exy\in\mathcal E(H_v)$, there is an $x$--$e$ path in $G_v[\{e,x,y\}]$. Together with the edge $ax$, this forms an $a$--$e$ path avoiding $d$ and $f$. If $df\in E(G_v)$, this edge is vertex-disjoint from the $a$--$e$ path; see \cref{fig:obstruction}(b). Their endvertices alternate in the order $a,d,e,f$, which contradicts \cref{lem:alternation}. Therefore $df\notin E(G_v)$. Since $dfy\in\mathcal E(H_v)$, the subgraph $G_v[\{d,f,y\}]$ is connected, so $fy\in E(G_v)$.

    The edge $ax$ together with a $d$--$x$ path in $G_v[\{d,x,z\}]$ forms an $a$--$d$ path using only vertices in $\{a,d,x,z\}$. The edges $by$ and $fy$ form the path $b$--$y$--$f$, which is vertex-disjoint from this $a$--$d$ path; see \cref{fig:obstruction}(c). Their endvertices alternate in the order $a,b,d,f$, which contradicts \cref{lem:alternation}.
\end{proof}

\begin{proposition}\label{prop:sound}
    Assume \cref{setting:reverse}. The instance represented by $Q$ is satisfiable.
\end{proposition}
\begin{proof}
    By \cref{lem:equality}, the ports of the equality gadget of each variable have the same bit. Assign each variable this bit. By \cref{obs:connection-bits}, the two variables in each equality constraint receive the same value and each clause port has bit $1$ exactly when its corresponding literal is true. By \cref{lem:clause}, each disjunction gadget has a port with bit $1$, so every clause is satisfied.
\end{proof}

\begin{theorem}\label{thm:main}
    It is $\mathrm{NP}$-complete to decide whether a linear $3$-uniform hypergraph of maximum degree at most four has a planar support.
\end{theorem}
\begin{proof}
    Let $Q$ be the plane graph representing an instance of \cref{prob:cubic-source}. By \cref{obs:polynomial-construction}, the hypergraph $H(Q)$ can be constructed in polynomial time. The gadget copies are linear and $3$-uniform. Since the connection triples are pairwise disjoint and they each contain at most one vertex from each gadget copy, $H(Q)$ is also linear and $3$-uniform. Every terminal belongs to at most two hyperedges of its gadget and exactly one connection triple. In each disjunction gadget, the internal vertices $x,y,z$ have degrees three, four and two, respectively. Each vertex $q_e$ or $q'_e$ belongs to exactly one hyperedge. Thus $H(Q)$ has maximum degree at most four.

    By \cref{prop:complete}, if the instance is satisfiable, then $H(Q)$ has a planar support. Conversely, given a planar support of $H(Q)$, choose a plane embedding and carry out the constructions in \cref{setting:reverse}. By \cref{prop:sound}, the instance is satisfiable. This is a polynomial-time reduction from \cref{prob:cubic-source} which, by \cref{lem:cubic-source}, is $\mathrm{NP}$-complete. Therefore the problem is $\mathrm{NP}$-hard.

    For membership in $\mathrm{NP}$, a certificate is a simple graph $G$ on the vertex set of the input hypergraph $H$. Such a graph has at most $\binom{|V(H)|}{2}$ edges, so its encoding has polynomial size. We can check in polynomial time that $G$ is planar and that $G[E]$ is connected for every hyperedge $E$ of $H$. Thus the problem belongs to $\mathrm{NP}$.
\end{proof}

\section{Concluding remarks}\label{concludingremarks}

Our reduction establishes that planar support recognition is $\mathrm{NP}$-complete for linear $3$-uniform hypergraphs of maximum degree at most four. For each fixed $k\in\{2,3\}$, the computational complexity of the following problem remains open.

\begin{problem}\label{openproblem}
    Given a linear $3$-uniform hypergraph of maximum degree at most $k$, does it have a planar support?
\end{problem}

The $k=2$ case of \cref{openproblem} is equivalent, under linear-time reductions, to recognising string graphs of maximum degree at most three. Chudnovsky, Eppstein and Fischer~\cite{ChudnovskyEppsteinFischer2025} explicitly leave the complexity of recognising such graphs open.

A \defn{string graph} is the intersection graph of a family of curves in the plane. For a hypergraph $H$, its \defn{hyperedge-intersection graph} has one vertex for each hyperedge, with two vertices adjacent precisely when their hyperedges intersect. A graph is \defn{subcubic} if its maximum degree is at most three.

\begin{proposition}\label{prop:degree-two}
    Let $H$ be a linear $3$-uniform hypergraph with maximum degree at most two. Let $F$ be its hyperedge-intersection graph. Then $H$ has a planar support if and only if $F$ is a string graph.
\end{proposition}
\begin{proof}
    The graph $F$ is subcubic, since each hyperedge of $H$ intersects at most three other hyperedges.

    \casen{Forward implication.}
    Suppose that $H$ has a plane support $G$. Then, for each hyperedge, $G$ has a two-edge path that spans it. If we view the images of these paths in the plane embedding of $G$ as a family of curves, they intersect exactly when two paths share a vertex, which happens exactly when the corresponding hyperedges intersect. Therefore, these curves form a string representation of $F$.

    \casen{Backward implication.}
    Suppose that $F$ is a string graph. By \cite[Theorem~7]{ChudnovskyEppsteinFischer2025}, there is a matching $M$ such that $F/M$ is planar.

    Let $B$ be the incidence graph of $H$. Each vertex in $H$ belongs to zero, one or two hyperedges. A vertex belonging to exactly two hyperedges is the middle vertex of a two-edge path in $B$ whose ends are the vertices representing those hyperedges. Since $H$ is linear, these paths are in one-to-one correspondence with the edges of $F$. Thus $B$ can be obtained from $F$ by subdividing each edge once and adding the vertices of $H$ of degree one or zero as leaves or isolated vertices, respectively. Let $B'$ be obtained from $B$ by contracting each two-edge path corresponding to an edge in $M$ to its middle vertex. Thus $B'$ is obtained from $F/M$, with parallel edges retained, by subdividing each edge once and adding leaves and isolated vertices. Since $F/M$ is planar, so is $B'$.
    
    Fix a plane embedding of $B'$. For each hyperedge $E$ whose representative in $F$ is unmatched by $M$, the vertex representing $E$ in $B'$ has the three vertices of $E$ as its neighbours. For each such vertex, delete it and add an edge between every non-adjacent pair of its neighbours. The new edges can be drawn around the three incident edges without crossings, so this preserves planarity. The resulting graph has vertex set $V(H)$. For each edge of $M$, let $E$ and $E'$ be the hyperedges corresponding to its ends. In the resulting graph, their common vertex is adjacent to the other two vertices of each hyperedge. Every hyperedge whose representative is unmatched by $M$ induces a $K_3$. Thus every hyperedge induces a connected subgraph, so the resulting graph is a planar support of $H$.
\end{proof}

\begin{corollary}\label{cor:degree-two}
    Planar support recognition for linear $3$-uniform hypergraphs of maximum degree at most two and subcubic string graph recognition are equivalent under linear-time reductions.
\end{corollary}
\begin{proof}
    Given a linear $3$-uniform hypergraph $H$ of maximum degree at most two, its hyperedge-intersection graph $F$ is subcubic and can be constructed in linear time. By \cref{prop:degree-two}, $H$ has a planar support if and only if $F$ is a string graph.

    Conversely, let $F$ be a simple subcubic graph. Let $H$ be the hypergraph with a vertex $x_e$ for each edge $e\in E(F)$ and, for each vertex $v\in V(F)$, a hyperedge consisting of the vertices $x_e$ corresponding to edges incident with $v$, together with $3-\deg_F(v)$ new vertices belonging only to this hyperedge. The resulting hypergraph $H$ is linear and $3$-uniform, has maximum degree at most two and has hyperedge-intersection graph isomorphic to $F$. This construction can be done in linear time and, by \cref{prop:degree-two}, $F$ is a string graph if and only if $H$ has a planar support.
\end{proof}

A polynomial-time algorithm or an $\mathrm{NP}$-completeness proof for the degree-two restriction would therefore settle the complexity of recognising subcubic string graphs.

\begin{acknowledgment}
    I am grateful to Johannes Carmesin for introducing me to this problem, as well as discussing ideas for possible constructions. I also thank Tim Planken and Will Turner for helpful discussions and for pointing out flaws in early attempts at a solution.
\end{acknowledgment}

\begin{aidisclosure}
    ChatGPT identified the connection with subcubic string graphs discussed in \cref{concludingremarks} and generated the proofs presented there, which the author reviewed and revised. ChatGPT also helped to fix a bug in the Python program used to find the disjunction gadget and assisted with reviewing the mathematical arguments. It was also used for proofreading, suggesting improvements to wording, generating all figures in TikZ and locating references. The author takes responsibility for the mathematical content, text and figures.
\end{aidisclosure}

\end{document}